\documentclass[final]{siamart251216}

\usepackage{graphicx} 
\usepackage{amsfonts,amsmath,amssymb}
\usepackage{booktabs,array,multirow}
\usepackage{cancel}
\usepackage[nocompress]{cite}
\usepackage{xcolor}
\usepackage{hyperref,url}
\usepackage{siunitx} %

\newsiamremark{remark}{Remark}
\newsiamremark{example}{Example}
\newsiamthm{assumption}{Assumption}
\newsiamthm{conjecture}{Conjecture}

\DeclareMathOperator{\spn}{span}

\definecolor{brilliantrose}{rgb}{1.0, 0.33, 0.64}
\definecolor{myviolet}{rgb}{0.21, 0.0, 0.85}
\definecolor{amethyst}{rgb}{0.6, 0.4, 0.8}
\definecolor{carrotorange}{rgb}{0.93, 0.57, 0.13}
\definecolor{tealgreen}{rgb}{0.0, 0.55, 0.50}

\usepackage{tikz, pgfplots, mathtools, tikz-cd}

\pgfplotsset{compat=1.18}

\def\C{\mathbb{C}}

\DeclareMathOperator{\dist}{dist}
\newcommand{\FG}{\mathrm{FG}}

\newcommand{\Wnum}{\mathcal{W}}

\theoremstyle{plain}
\theoremstyle{definition}
\theoremstyle{remark}

\title{An Elman-type bound for flexible GMRES} 

\author{Stefan G\"{u}ttel\thanks{Department of Mathematics, The University of Manchester, Oxford Road, Manchester, M13\,9PL, United Kingdom, \texttt{stefan.guettel@manchester.ac.uk}}  \and
Lauri Nyman\thanks{Department of Mathematics, The University of Manchester, Oxford Road, Manchester, M13\,9PL, United Kingdom, \texttt{lauri.nyman@manchester.ac.uk} (corresponding author)}}

\begin{document}
\maketitle

\begin{center}
    \emph{Dedicated to the memory of Howard Elman (1954--2025).}
\end{center}
\medskip

\begin{abstract}
Flexible GMRES (FGMRES) is an iterative solver for systems of linear equations with inexact or iterative preconditioning. Despite its widespread use, rigorous convergence guarantees for FGMRES remain limited compared with those available for standard GMRES. We extend the classical field-of-values convergence bound of Elman to FGMRES when the variable preconditioners approximate a fixed reference preconditioner. We prove that sufficiently accurate applications of the reference preconditioner guarantee geometric convergence of FGMRES. 
We also provide explicit bounds on the admissible preconditioning errors and characterize the sharpest guaranteed contraction factor obtainable within our framework. Numerical experiments illustrate the theoretical findings and demonstrate the benefits of controlling the variation among the preconditioners.
\end{abstract}



\pagestyle{myheadings}
\thispagestyle{plain}
\markboth{S.~G\"{U}TTEL AND L.~NYMAN}{FLEXIBLE GMRES}

\section{Introduction}

The convergence analysis of the generalized minimal residual (GMRES) method~\cite{SaadSchultz1986} for nonsymmetric linear systems
$Ax=b$, with $A\in\mathbb{C}^{N\times N}$ and $b,x\in\mathbb{C}^N$, has a long history. 
One of the earliest and most influential convergence results for GMRES predates the introduction of the method itself. 
It was established by Howard Elman in his 1982 PhD thesis for the generalized conjugate residual (GCR) method, which 
he also introduced~\cite{Elman1982}. In exact arithmetic and in the absence of breakdown, GCR and GMRES are mathematically equivalent, and hence Elman's convergence bound applies equally to GMRES. 
Elman's bound was subsequently extended and sharpened in several works, including~\cite{EisenstatElmanSchultz1983,starke1997field,EiermannErnst2001,beckermann2005some,embree2025}; see also~\cite[Section~1]{liesen2012field} for a historical account.

Let $x_0$ be an initial approximation to the solution $x$, let $x_1,x_2,\ldots$ denote the GMRES iterates, and define the corresponding residuals by $r_j:=b-Ax_j$.
One of the simplest forms of Elman's bound is
\[
    \|r_j\| \leq \|r_0\|\rho_A^j,
    \qquad
    \rho_A := \sqrt{1-\frac{\delta_A^2}{\|A\|^2}},
\]
where
\[
    \delta_A := \dist\bigl(0,\Wnum(A)\bigr)
\]
denotes the distance of the origin from the field of values
\[
    \Wnum(A):=\{x^*Ax:\|x\|=1\}.
\]
Throughout, vector and matrix norms are the Euclidean and induced spectral norms, respectively.
The significance of Elman's bound lies in its guarantee of geometric convergence without requiring $A$ to be normal or even diagonalizable.
In particular, if the field of values is well separated from the origin relative to $\|A\|$, then $\rho_A$ is small and the bound predicts rapid convergence.
On the other hand, the bound becomes uninformative when $0\in\Wnum(A)$.

In practice, GMRES is commonly accelerated by preconditioning.
Given a nonsingular right preconditioner $M\in\mathbb{C}^{N\times N}$, one applies GMRES to the equivalent system
$AM^{-1}y=b$, with $x=M^{-1}y$.
The flexible GMRES (FGMRES) method~\cite{saad1993flexible} generalizes this approach by allowing for preconditioners $M_j$ that vary from one iteration to the next.
Pseudocode for FGMRES is given in Figure~\ref{fig:fgmres}.
This flexibility is particularly valuable when preconditioning involves the approximate solution of an inner linear system, or when the applied preconditioners $M_j$ are approximations to a fixed reference preconditioner $M$.
Such situations arise, for example, in the important class of (Jacobian-free) Newton--Krylov methods for solving nonlinear equations~\cite{knoll2004jacobian}.

Despite its widespread use, the convergence behavior of FGMRES 
is considerably less well understood than that of standard GMRES. Simoncini and Szyld~\cite{simoncini2002flexible} studied algebraic properties of the approximation spaces generated by flexible inner--outer Krylov subspace methods. 
For symmetric positive definite problems, convergence analyses of conjugate gradients~(CG) with variable preconditioning have been developed by Notay~\cite{notay2000flexible} and Knyazev and  Lashuk~\cite{knyazev2007steepest}. In particular, Notay's analysis shows that sufficiently small variations in the 
preconditioner need not significantly affect the CG convergence. 

In recent work~\cite{GN26}, we derived an a priori bound for the FGMRES residual $r_m^\mathrm{FG}$ of the form
\begin{equation}\label{eq:oldbnd}
    \|r_m^\mathrm{FG}\|
    \leq
    \|r_0\|
    \frac{\mu^{m/2}}{\sqrt{U_m\left(\frac{1}{2\mu}\right)}},
\end{equation}
where $U_m$ denotes the Chebyshev polynomial of the second kind of degree $m$.
Here, the parameter $\mu$ measures how accurately the variable preconditioners $M_j$ approximate the original matrix $A$.
More precisely, writing $z_j=M_j^{-1}v_j$, where $v_j$ denotes the $j$th Arnoldi basis vector, we assumed in~\cite{GN26} that
\begin{equation}\label{eq:mu}
    \|v_j-Az_j\|
    =
    \|v_j-AM_j^{-1}v_j\|
    \leq \mu \leq \frac12
\end{equation}
for all $j=1,\ldots,m$.
The bound~\eqref{eq:oldbnd} guarantees convergence of FGMRES for every $\mu\leq 1/2$.
Moreover, in~\cite{GN26} we constructed a sequence of adversarial preconditioners for which equality holds in~\eqref{eq:oldbnd}.
Thus, this bound is sharp and cannot be improved without imposing additional assumptions on the problem.

The present paper develops a new a priori convergence analysis that explicitly incorporates information about the coefficient matrix $A$ and the variable preconditioners $M_j$.
Rather than measuring the accuracy of the preconditioners relative to $A$, we compare them with a fixed, nonsingular reference preconditioner $M$.
One of our main results (Corollary~\ref{cor:simplest-explicit}) establishes the geometric convergence bound
\begin{equation}\label{eq:newbnd}
    \|r_m^\mathrm{FG}\|
    \leq
    \|r_0\|(\rho_B+4\varepsilon)^m,
\end{equation}
where $B:=AM^{-1}$ and $\rho_B$ is the corresponding Elman contraction factor,
\[
    \rho_B
    :=
    \sqrt{1-\frac{\delta_B^2}{\|B\|^2}},
    \qquad
    \delta_B:=\dist\bigl(0,\Wnum(B)\bigr).
\]
The parameter $\varepsilon$ measures the accuracy with which each variable preconditioner approximates $M$, in the sense that
\begin{equation}\label{eq:bndintro}
    \|v_j-Mz_j\|
    =
    \|v_j-MM_j^{-1}v_j\|
    \leq \varepsilon
\end{equation}
for all $j=1,\ldots,m$.

The bound~\eqref{eq:newbnd} shows that, provided $\varepsilon$ is sufficiently small, FGMRES inherits essentially the same geometric convergence rate as standard GMRES applied to the fixed preconditioned operator $B$.
In particular, setting $\varepsilon=0$ recovers the classical Elman bound for GMRES applied to $B$.
More generally, whenever $\rho_B+4\varepsilon<1$, the FGMRES residuals converge geometrically.
A notable feature of~\eqref{eq:newbnd} is that the contraction factor $\rho_B+4\varepsilon$ is independent of the iteration count $m$, despite the introduction of a new preconditioning error at every iteration.

Our results complement those of~\cite{GN26} by identifying a setting in which the worst-case behavior described by~\eqref{eq:oldbnd} can be ruled out.
While that bound is sharp for suitably chosen adversarial preconditioners, we show that attaining such worst-case behavior requires sufficiently large variations among the preconditioners.
In contrast, when the variable preconditioners consistently approximate a common reference preconditioner $M$, and the field of values of $AM^{-1}$ is separated from the origin, FGMRES admits a uniform geometric convergence bound.
Thus, the convergence behavior is governed not merely by the accuracy of the individual inner solves relative to $A$, but also by their proximity to a common preconditioner and by the field-of-values properties of the associated preconditioned operator.

The remainder of this paper is organized as follows.
In section~\ref{sec:elman}, 
we establish a residual contraction bound for FGMRES with inexact applications of a fixed reference preconditioner. This bound is given in terms of the accumulated preconditioning errors, for which we derive a recurrence. In section~\ref{sec:geom_conv}, we combine these results into an Elman-type geometric convergence bound for FGMRES. We also characterize the admissible preconditioning errors and the corresponding guaranteed contraction factors. 
In section~\ref{sec:experiments}, we illustrate our theoretical results with numerical experiments on a convection--diffusion problem, including cases where previous convergence bounds are inapplicable.
Finally, sections~\ref{sec:discuss} and~\ref{sec:conclude} discuss the implications of our results and outline directions for future research.

\begin{figure}[ht]
    \centering
    \begin{minipage}{1\textwidth}
        \hrule \vspace{2mm}
        \textbf{Input:} Matrix $A\in\C^{N\times N}$, vector $b\in\C^N$, initial guess $x_0\in\C^N$, $m\geq 1$ \\[1mm]
        $r_0 := b - Ax_0$; $\beta := \| r_0\|$; $v_1 := r_0/\beta$ \\[1mm]
        For $j=1,\ldots,m$
        \begin{itemize}
            \item[] $z_j := M_j^{-1} v_j$ \hfill \textit{\small (Approximately solves $M z_j\approx v_j$)}
            \item[] $w := A z_j$
            \item[] For $i = 1,\dots,j$
                  \begin{itemize}
                      \item[] $h_{i,j} := v_i^* w$; \quad $w :=  w - h_{i,j}v_i$
                  \end{itemize}
            \item[] $h_{j+1,j} := \| w\|$; \quad $v_{j+1} := w / h_{j+1,j}$
        \end{itemize}
        \smallskip
        Define $Z_{m} := [ z_1,z_2,\ldots,z_{m} ]$ and let $\underline{H_m} \in \C^{(m+1)\times m}$ be the upper Hessenberg matrix of coefficients $h_{i,j}$. \\[2mm]
         Compute $x_m^{\mathrm{FG}}:= x_0 + Z_m y_m$, where $y_m$ minimizes $\|\beta e_1 - \underline{H_m} y \|$. That is, the residual norm $\|r_m^{\mathrm{FG}}\| = \| b - A x_m^{\mathrm{FG}} \|$ is minimized over all $x \in x_0 + \spn(Z_m)$.\\ 
        \hrule
    \end{minipage}
    \caption{Pseudocode of FGMRES~\cite{saad1993flexible}}
    \label{fig:fgmres}
\end{figure}

\section{A convergence bound for inexact preconditioning}
\label{sec:elman}

Throughout this paper, we let $V_m = [v_1,\dots,v_m]$, $Z_m$ and
$\underline{H_m}$ be defined as in Figure~\ref{fig:fgmres}, and we assume that $r_{j}^{\FG} \neq 0$ for $j<m$. We denote by $M \in \C^{N\times N}$ a reference preconditioner as follows.

\begin{assumption}[Reference preconditioner]
\label{ass:ref}
Let $M \in \C^{N\times N}$ be a reference preconditioner such that $B := AM^{-1}$ satisfies
\begin{equation}
\label{eq:delta}
  \delta_B := \dist\bigl(0,\Wnum(B)\bigr) > 0,
\end{equation}
where $\Wnum(B) := \{x^{*}Bx : \|x\| = 1\}$ denotes the field of values of $B$.
We write $\gamma_B:=\delta_B/\|B\|\in(0,1]$.
\end{assumption}

We denote by $\varepsilon_j$ the residual norm of the inner system $Mz_j=v_j$, while $F_m$ contains the negatives of the corresponding residual vectors:
\begin{equation}
\label{eq:fj}
  f_j := v_j - Mz_j = \bigl(I-MM_j^{-1}\bigr)v_j,
  \qquad
  \varepsilon_j := \|f_j\|,
  \qquad
  F_m := -[\,f_1\ \cdots\ f_m\,].
\end{equation}
By construction, we have
\begin{equation}
\label{eq:AZ}
  MZ_m=V_m+F_m,
  \qquad AZ_m = B(V_m + F_m).
\end{equation}
Further, we denote by $\varepsilon$ a uniform upper bound for the inner residual norms~$\varepsilon_j$, that is, $\varepsilon_j \le \varepsilon$ for all $j$. %

\subsection{Recursive bound}

Least-squares orthogonality gives
\begin{equation}
\label{eq:residual_orth}
  r_m^{\FG}\perp\spn(AZ_m),
  \qquad
  (r_m^{\FG})^{*}r_\ell^{\FG}=\|r_m^{\FG}\|^2,
  \qquad 0\le \ell\le m.
\end{equation}
Indeed, $r_\ell^{\FG}-r_m^{\FG}\in\spn(AZ_m)$, so the second formula is a corollary of the first one.

With $\gamma_B$ as in Assumption~\ref{ass:ref}, we denote by $\rho_B := \sqrt{1-\gamma_B^2}$ the contraction factor of Elman's bound for the exact GMRES method applied with~$B$. For $j \ge 1$ and $r_j^{\FG}\neq0$, we define the normalized residual and the true contraction factor by
\begin{equation}
\label{eq:normalized_residuals}
  \widehat r_j^{\FG} := \frac{r_j^{\FG}}{\|r_j^{\FG}\|},
  \qquad
  \rho_j^{\FG} := \frac{\|r_j^{\FG}\|}{\|r_{j-1}^{\FG}\|},
\end{equation}
with $\widehat r_0^{\FG} := r_0/\|r_0\|$.

\begin{theorem}[Recursive bound]
\label{thm:Elman-like}
Let $m\in\mathbb{Z}^{+}$ with $r_{m-1}^{\FG}\neq0$, and set
\begin{equation}
\label{eq:eta}
  \eta_m:=\bigl\|F_mV_m^{*}\widehat r_{m-1}^{\FG}\bigr\|.
\end{equation}
If $\eta_m<\gamma_B$, then
\begin{equation}
\label{eq:onestep}
  \|r_m^{\FG}\|\le\phi(\eta_m)\|r_{m-1}^{\FG}\|,
  \quad
  \phi(\eta):=\rho_B\sqrt{1-\eta^2}+\gamma_B\eta,
  \quad 0\le\eta<\gamma_B.
\end{equation}
\end{theorem}

\begin{proof}
For any $\alpha\in\C$, it holds that $x_{m-1}^{\FG}+\alpha Z_mV_m^{*}r_{m-1}^{\FG} \in x_0+\spn(Z_m)$. Hence, least-squares minimality gives
\[
  \|r_m^{\FG}\|
  \le\bigl\|r_{m-1}^{\FG}-\alpha AZ_mV_m^{*}r_{m-1}^{\FG}\bigr\|.
\]
Using \eqref{eq:AZ} and $V_mV_m^{*}\widehat r_{m-1}^{\FG}=\widehat r_{m-1}^{\FG}$,
dividing by $\|r_{m-1}^{\FG}\|$, and applying the triangle inequality yields
\[
\begin{aligned}
  \frac{\|r_m^{\FG}\|}{\|r_{m-1}^{\FG}\|}
  &\le\bigl\|\widehat r_{m-1}^{\FG}
  -\alpha B\widehat r_{m-1}^{\FG}
  -\alpha BF_mV_m^{*}\widehat r_{m-1}^{\FG}\bigr\|\\
  &\le\bigl\|\widehat r_{m-1}^{\FG}
  -\alpha B\widehat r_{m-1}^{\FG}\bigr\|+|\alpha|\|B\|\eta_m,
\end{aligned}
\]
where the last term uses the definition of $\eta_m$ in \eqref{eq:eta}.
For any fixed $|\alpha|$, choose the phase of $\alpha$ so that
$\alpha(\widehat r_{m-1}^{\FG})^{*}B\widehat r_{m-1}^{\FG}$ is real and nonnegative. Expanding the squared norm and using
$|(\widehat r_{m-1}^{\FG})^{*}B\widehat r_{m-1}^{\FG}|\ge\delta_B$ yields
\begin{equation}
\label{eq:contraction_eta}
  \frac{\|r_m^{\FG}\|}{\|r_{m-1}^{\FG}\|}
  \le\sqrt{1-2\delta_B|\alpha|+\|B\|^2|\alpha|^2}+\|B\|\eta_m|\alpha|.
\end{equation}
Minimizing the right-hand side over $|\alpha|$ yields the choice
\[
  |\alpha|=\frac{1}{\|B\|}
  \left(\gamma_B-\frac{\rho_B\eta_m}{\sqrt{1-\eta_m^2}}\right),
\]
which is nonnegative given that $\eta_m<\gamma_B$ (and is hence an admissible choice). This choice makes the right-hand side of \eqref{eq:contraction_eta} equal to $\phi(\eta_m)$ and thus proves~\eqref{eq:onestep}.
\end{proof}

For $\eta_m = 0$ (in particular, when $M_j = M$ for all $j$), the contraction factor becomes $\phi(0) = \rho_B$, and hence Theorem~\ref{thm:Elman-like} reduces to Elman's
bound for GMRES applied to~$B$.

\subsection{Bounding the perturbation \texorpdfstring{$\eta_m$}{eta}}

From \eqref{eq:fj}, we can directly deduce that 
\begin{equation}
\label{eq:crude}
  \eta_m \;\le\; \|F_m\|_2 \;\le\; \|F_m\|_F
  \;=\;\Bigl(\textstyle\sum_{j\le m}\varepsilon_j^{2}\Bigr)^{1/2},
\end{equation}
which for $\varepsilon_j \le \varepsilon$ gives
$\eta_m \le \varepsilon\sqrt{m}$ and hence a guaranteed contraction whenever $\varepsilon\sqrt{m}<\gamma_B$. %
When the iteration count $m$ increases, however, the bound $\eta_m \le \varepsilon\sqrt{m}$ deteriorates and eventually cannot be used to guarantee the condition $\eta_m<\gamma_B$ of Theorem~\ref{thm:Elman-like}. For $\varepsilon>0$, this happens at iteration $m_*=\lceil(\gamma_B/\varepsilon)^2\rceil$. %

Lemma~\ref{lem:eta_recurrence} below gives a recurrence for $\eta_m$ that yields a sharper bound than $\eta_m \le \varepsilon\sqrt{m}$. %
\begin{lemma}[Perturbation recurrence]
\label{lem:eta_recurrence}
Let $\eta_m$ be defined as in Theorem~\ref{thm:Elman-like}, and let $\rho_m^{\FG}$ be as in \eqref{eq:normalized_residuals}. For every $m\ge1$ such that $r_m^{\FG}\neq0$, it holds that
\begin{equation}
\label{eq:eta_recurrence}
  \eta_{m+1}\le \rho_m^{\FG}\eta_m+\varepsilon_{m+1}\sqrt{1-(\rho_m^{\FG})^2},
\end{equation}
where $\eta_1=\varepsilon_1$.
\end{lemma}

\begin{proof}
Since $\widehat r_0^{\FG}=v_1$, we have $\eta_1=\|f_1\|=\varepsilon_1$.
Now, let $m\ge1$. It holds that $\spn(V_m)=\spn\{r_0\}+\spn(AZ_{m-1})$. Both $\widehat r_m^{\FG}$ and $\widehat r_{m-1}^{\FG}$ are orthogonal to $\spn(AZ_{m-1})$, and
\eqref{eq:residual_orth} gives
\[
  r_0^{*}(\widehat r_m^{\FG}-\rho_m^{\FG}\widehat r_{m-1}^{\FG})
  =\|r_m^{\FG}\|-\rho_m^{\FG}\|r_{m-1}^{\FG}\|=0.
\]
Thus $\widehat r_m^{\FG}-\rho_m^{\FG}\widehat r_{m-1}^{\FG}\perp\spn(V_m)$. Since $\widehat r_m^{\FG}\in\spn(V_{m+1})$, it holds that $\widehat r_m^{\FG}=\rho_m^{\FG}\widehat r_{m-1}^{\FG}+\alpha_m v_{m+1}$ for some scalar $\alpha_m$, where $|\alpha_m|=\sqrt{1-(\rho_m^{\FG})^2}$ since $\widehat r_m^{\FG}$ is unit length. It follows that
\[
  F_{m+1}V_{m+1}^{*}\widehat r_m^{\FG}
  =\rho_m^{\FG}F_mV_m^{*}\widehat r_{m-1}^{\FG}-\alpha_m f_{m+1}.
\]
Taking norms proves \eqref{eq:eta_recurrence}.
\end{proof}

Applying the Cauchy--Schwarz inequality to the right-hand side of \eqref{eq:eta_recurrence} gives $\eta_{m+1}^2\le\eta_m^2+\varepsilon_{m+1}^2$, which implies \eqref{eq:crude} by induction. As such, \eqref{eq:eta_recurrence} is never worse than \eqref{eq:crude}.

The inequality \eqref{eq:eta_recurrence} also implies that if the residual contracts geometrically with factor $\rho$ and $\varepsilon_j \le \varepsilon$ for all $j$, then $\eta_m$ is bounded by a geometric series taking the value $\varepsilon\sqrt{(1+\rho)/(1-\rho)}$. Crucially, $\eta_m$ is bounded by a fixed value for all $m$ (as opposed to in \eqref{eq:crude}, where the bound grows proportionally to $\sqrt{m}$). Conversely, a uniform bound on $\eta_m$ strictly below $\gamma_B$ guarantees geometric convergence by Theorem~\ref{thm:Elman-like}. This suggests an inductive argument for the geometric convergence of FGMRES, which we develop in the next section.

\section{A geometric Elman-type bound}
\label{sec:geom_conv}

We now state our main convergence results, resolving the recursive bound from the previous section into an a priori geometric convergence bound. The  assumption of bounded inner residuals $\varepsilon_j\leq \varepsilon$ allows for that.

\subsection{Main results}

\begin{theorem}[Elman-like bound for FGMRES]
\label{thm:main}
Define
\begin{equation}
\label{eq:Fdef}
  U(\rho)
  \;:=\;
  \sqrt{\frac{1-\rho}{1+\rho}}\,
  \left(\gamma_B\rho
  -\rho_B\sqrt{1-\rho^{2}}\right),
  \qquad \rho \in (0,1).
\end{equation}
For all $\rho \in (0,1)$ that satisfy
\begin{equation}
\label{eq:fixedpoint}
  \varepsilon \;\le\; U(\rho),
\end{equation}
where $\varepsilon$ is an upper bound on the preconditioning errors $\varepsilon_j$ of \eqref{eq:fj}, we have
\begin{equation}
\label{eq:main}
  \bigl\|r_m^{\FG}\bigr\| \;\le\; \rho\,\bigl\|r_{m-1}^{\FG}\bigr\|
  \quad\text{for all } m\in\mathbb{Z}^{+},
  \qquad\text{and hence}\qquad
  \bigl\|r_m^{\FG}\bigr\| \;\le\; \rho^{\,m}\,\|r_0\| .
\end{equation}
\end{theorem}

\begin{proof}
Let $\rho\in(0,1)$ satisfy \eqref{eq:fixedpoint}. We show that
the actual residual ratio $\rho_m^{\FG}=\|r_m^{\FG}\|/\|r_{m-1}^{\FG}\|$
is at most this fixed number $\rho$ at every iteration $m$ for which $r_{m-1}^{\FG}\neq0$.
If $r_m^{\FG}=0$, the ratio is zero and the bound holds trivially. Our main tool is Theorem~\ref{thm:Elman-like} which states that, if $\eta_m<\gamma_B$, where $\eta_m$ is defined as in \eqref{eq:eta}, then $\rho_m^{\FG}\le\phi(\eta_m)$.

Since $\phi'(\eta)=\gamma_B-\rho_B\eta/\sqrt{1-\eta^2}>0$ for $0\le\eta<\gamma_B$, the function $\phi$ is increasing on $[0,\gamma_B)$. As such, it suffices to find a constant
$\eta<\gamma_B$ such that $\eta_m\le\eta$ at every iteration and
$\phi(\eta)\le\rho$. We use the constant
\[
  \eta:=\varepsilon\sqrt{\frac{1+\rho}{1-\rho}}.
\]
First, we verify $\eta<\gamma_B$ and $\phi(\eta)\le\rho$.
By \eqref{eq:Fdef}, condition~\eqref{eq:fixedpoint} gives
\[
  \eta\le\gamma_B\rho-\rho_B\sqrt{1-\rho^2}<\gamma_B.
\]
Since $\phi$ is increasing on $[0,\gamma_B)$, its formula in
\eqref{eq:onestep} gives
\[
  \phi(\eta)\le\phi\bigl(\gamma_B\rho-\rho_B\sqrt{1-\rho^2}\bigr)=\rho.
\]
As such, $\eta_m\le\eta$ implies $\rho_m^{\FG}\le\phi(\eta_m)$ which can be further bounded from above by $\phi(\eta)\le\rho$. In other words, $\rho_m^{\FG}\le\rho$ if $\eta_m\le\eta$.

We next prove $\eta_m\le\eta$ by induction. For $m=1$, Lemma~\ref{lem:eta_recurrence} gives
$\eta_1=\varepsilon_1\le\eta$.
Suppose now that $\eta_m\le\eta$ and $r_m^{\FG}\neq0$.
Then, $\rho_m^{\FG}\le\rho$, and hence
\[
  \sqrt{1-(\rho_m^{\FG})^2}
  =(1-\rho_m^{\FG})\sqrt{\frac{1+\rho_m^{\FG}}{1-\rho_m^{\FG}}}
  \le (1-\rho_m^{\FG})\sqrt{\frac{1+\rho}{1-\rho}},
\]
which implies $\varepsilon\sqrt{1-(\rho_m^{\FG})^2}\le(1-\rho_m^{\FG})\eta$. Combining this with Lemma~\ref{lem:eta_recurrence} yields
\[
  \eta_{m+1}
  \le \rho_m^{\FG}\eta+\varepsilon\sqrt{1-(\rho_m^{\FG})^2}
  \le \rho_m^{\FG}\eta+(1-\rho_m^{\FG})\eta=\eta.
\]
\end{proof}

To determine the largest admissible preconditioning error $\varepsilon$ and the sharpest contraction factor provided by Theorem~\ref{thm:main}, we examine the function $U$.

\begin{lemma}[Maximal admissible preconditioning error]
\label{lem:max_eps}
Let $U$ be defined as in \eqref{eq:Fdef}. The following statements hold.
\begin{enumerate}
\item[(i)]
The function $U$ is strictly concave on $(0,1)$ and has a unique maximizer $\rho_{\max}\in(\rho_B,1)$. 

\item[(ii)]
The maximizer $\rho_{\max}$ is the unique solution in $(\rho_B,1)$ to $U'(\rho)=0$, or equivalently, the equation
\begin{equation}
\label{eq:rho_star_max}
  \gamma_B(\rho^2+\rho-1)
  =\rho_B(1+\rho)\sqrt{1-\rho^2}.
\end{equation}

\item[(iii)]
The maximal admissible preconditioning error is
\begin{equation}
\label{eq:eps_max}
  \varepsilon_{\max}=U(\rho_{\max}).
\end{equation}
Theorem~\ref{thm:main} yields a geometric convergence bound if and only if $\varepsilon\le\varepsilon_{\max}$.
\end{enumerate}
\end{lemma}

\begin{proof}
(i) Rewriting \eqref{eq:Fdef} as
\[
  U(\rho)=\gamma_B\rho\sqrt{\frac{1-\rho}{1+\rho}}-\rho_B(1-\rho)
\]
and differentiating gives
\[
  U'(\rho)=\gamma_B\frac{1-\rho-\rho^2}{(1+\rho)\sqrt{1-\rho^2}}+\rho_B,
  \qquad
  U''(\rho)=\gamma_B\frac{\rho-2}{(1+\rho)(1-\rho^2)^{3/2}}<0.
\]
Thus, $U$ is strictly concave. Since $U$ is positive on $(\rho_B,1)$ and approaches zero at both endpoints, it has a unique maximizer in this interval.

(ii) Since $\rho_{\max}$ is the unique maximizer of $U$, it is the unique solution to $U'(\rho)=0$. The equation $U'(\rho)=0$ is algebraically equivalent to \eqref{eq:rho_star_max}.

(iii) The largest possible value for $\varepsilon$ is attained at the maximizer $\rho_{\max}$, that is, $\varepsilon_{\max}=U(\rho_{\max})$. As such, the condition $\varepsilon \le U(\rho)$ of Theorem~\ref{thm:main} can be satisfied for some $\rho \in (0,1)$ if and only if $\varepsilon\le\varepsilon_{\max}$. %
\end{proof}

The following corollary states a simple explicit convergence bound. It shows that the guaranteed contraction factor is close to the exact Elman contraction factor $\rho_B$ whenever $\varepsilon$ is small relative to $\rho_B$.
\begin{corollary}%
\label{cor:simple-explicit}
If $\varepsilon\le\frac{1-\rho_B}{4}$, then
\[
\bigl\|r_m^{\FG}\bigr\|\le(\rho_B+3\varepsilon)^{\,m}\|r_0\|,
\]
for all $m\in\mathbb{Z}^{+}.$ 
\end{corollary}

\begin{proof}
A tedious but straightforward algebraic manipulation shows that $U(\rho_B+3\varepsilon) \ge \varepsilon$ whenever  $\varepsilon\le\frac{1-\rho_B}{4}$. Thus \eqref{eq:fixedpoint} holds, and Theorem~\ref{thm:main} gives the result.
\end{proof}

It is possible to simplify the statement of Corollary~\ref{cor:simple-explicit} even further by weakening the geometric factor to $\rho_B+4\varepsilon$, which lets us remove the restriction on the value of~$\varepsilon$. Note that for $\varepsilon > \frac{1-\rho_B}{4}$, it holds that $\rho_B+4\varepsilon > 1$, and hence the weakened bound holds trivially in this region. This is stated formally in  Corollary~\ref{cor:simplest-explicit} below.
\begin{corollary}%
\label{cor:simplest-explicit}
For all $\varepsilon \geq 0$ and $m\in\mathbb{Z}^{+}$, 
\[
\bigl\|r_m^{\FG}\bigr\|\le(\rho_B+4\varepsilon)^{\,m}\|r_0\|.
\]
\end{corollary}

\subsection{Computing $\rho_{\max}$, $\varepsilon_{\max}$ and $\rho^\star$}
Equation~\eqref{eq:rho_star_max} provides a way to compute $\rho_{\max}$ by bisection: the left-hand side minus the right-hand side equals $-\gamma_B$ at $\rho_B$ and $\gamma_B$ at $1$, and its only zero is $\rho_{\max}$ in this interval. $\varepsilon_{\max}$ can then be computed as $\varepsilon_{\max}=U(\rho_{\max})$ as per \eqref{eq:eps_max}.

Since the function $U$ is concave by Lemma~\ref{lem:max_eps}, the condition $\varepsilon \leq U(\rho)$ of Theorem~\ref{thm:main} holds as an equality for the smallest value of $\rho$ that satisfies it. In other words, the smallest contraction factor provided by Theorem~\ref{thm:main} is $\rho^{\star} \;:=\; \min\bigl\{\rho \in (\rho_B,1) \;:\; U(\rho) = \varepsilon\bigr\}$.
Once $\rho_{\max}$ is known, we can compute $\rho^\star$ by solving $U(\rho)=\varepsilon$ on $[\rho_B,\rho_{\max}]$, also via bisection: since $U$ is strictly increasing in this interval, it has a unique root.

\subsection{Visualizations}

\begin{figure}[ht]
    \centering
        \begin{tikzpicture}
            \begin{axis}[
                width=0.55\textwidth,
                height=0.35\textwidth,
                xlabel={$\gamma_B$},
                ylabel={$\varepsilon_{\max}$},
                ymin=0, ymax=0.32,
                xmin=0, xmax=1.05,
                grid=both,
                major grid style={dashed, gray!30}
            ]
            \addplot[thick, myviolet] coordinates {
                (0.01,0.0000125004) (0.05,0.0003127445) (0.10,0.0012539274) (0.15,0.0028325181)
                (0.20,0.0050638795) (0.25,0.0079704308) (0.30,0.0115826649) (0.35,0.0159406312)
                (0.40,0.0210960585) (0.45,0.0271153965) (0.50,0.0340842356) (0.55,0.0421138723)
                (0.60,0.0513513766) (0.65,0.0619956749) (0.70,0.0743246315) (0.75,0.0887438893)
                (0.80,0.1058834216) (0.81,0.1097199363) (0.82,0.1137169297) (0.83,0.1178877461)
                (0.84,0.1222477521) (0.85,0.1268147896) (0.86,0.1316097667) (0.87,0.1366574449)
                (0.88,0.1419875050) (0.89,0.1476360241) (0.90,0.1536475762) (0.91,0.1600783108)
                (0.92,0.1670006295) (0.93,0.1745106105) (0.94,0.1827404513) (0.95,0.1918808231)
                (0.96,0.2022249157) (0.97,0.2142672292) (0.98,0.2289738990) (0.985,0.2379628147)
                (0.99,0.2488445773) (0.995,0.2633906999) (0.9975,0.2739314969) (0.999,0.2834660407)
                (0.9995,0.2883372830) (1.00,0.3002831060)
            };
            \end{axis}
        \end{tikzpicture}
    \caption{The maximum admissible preconditioning error $\varepsilon_{\max}$ as a function of $\gamma_B = \delta_B/\|B\|$. Theorem~\ref{thm:main} yields a geometric bound for $\varepsilon\le\varepsilon_{\max}$.}
    \label{fig:max_admin}
\end{figure}
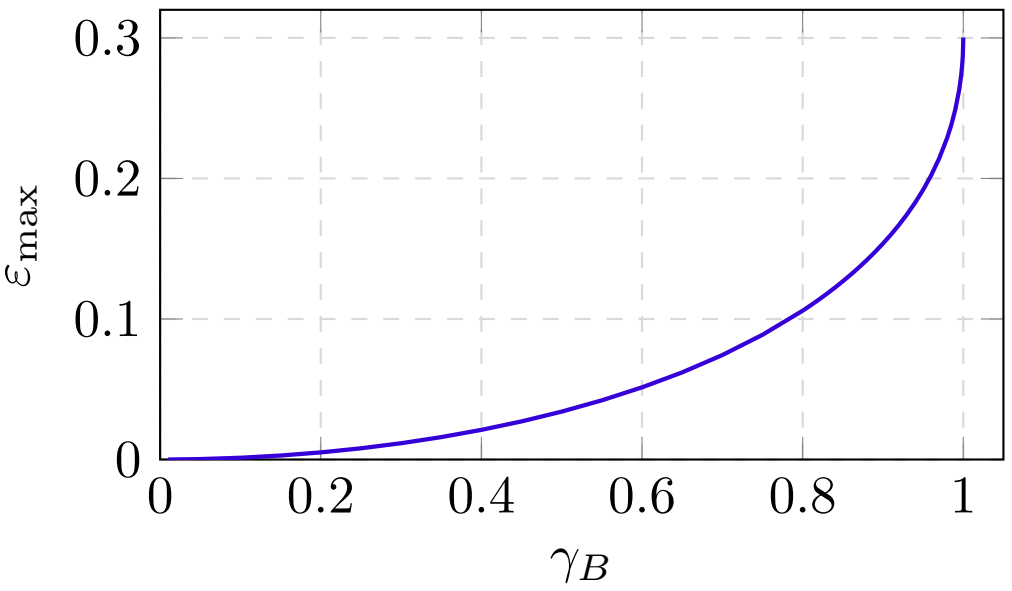

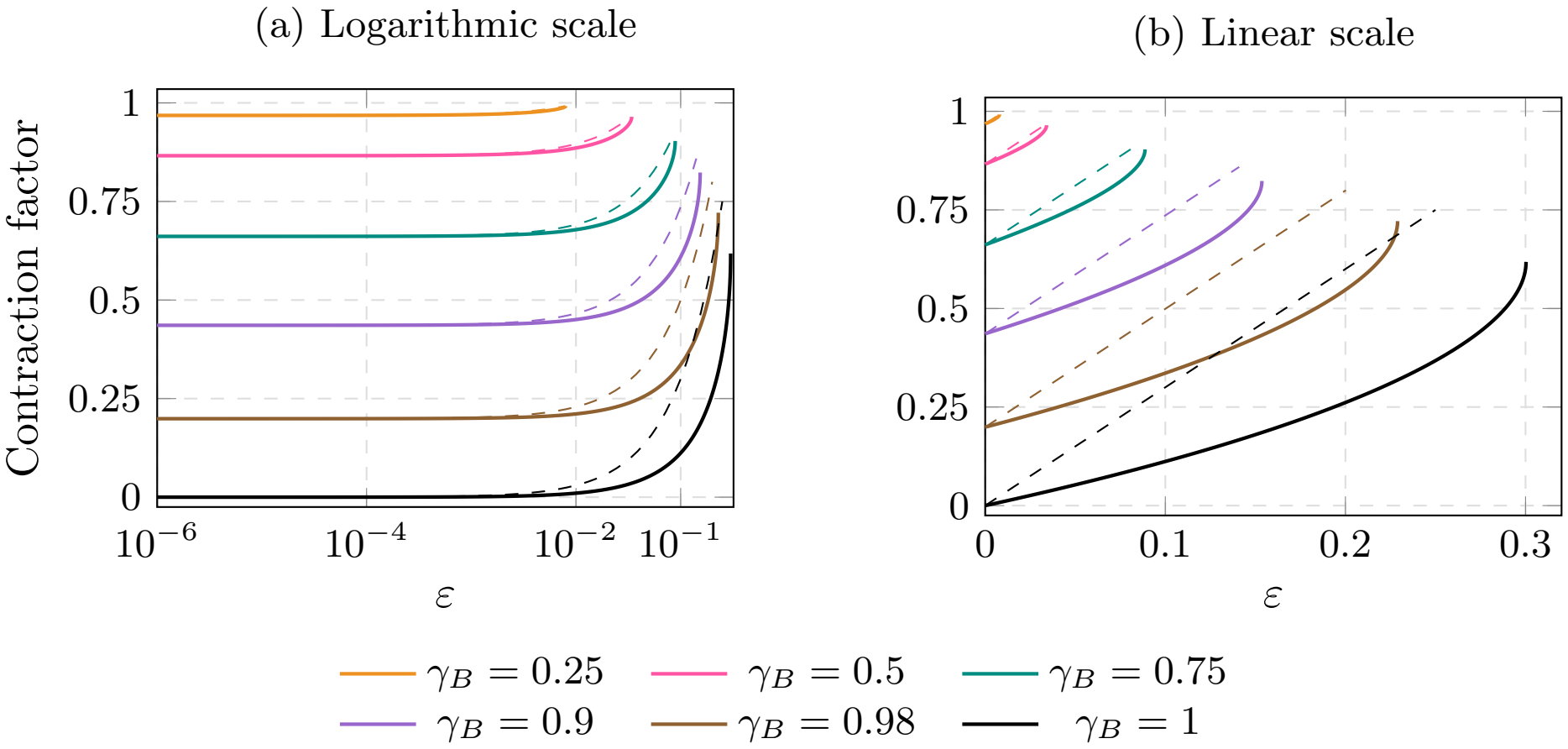
\begin{figure}[ht]
    \centering
    \newcommand{\plotsimplebound}[2]{%
        \addplot[thin, #2, dashed, mark=none,
            forget plot, domain=0:1, samples=81]
            ({simpletol(x,(1-sqrt(1-#1^2))/4)},
             {sqrt(1-#1^2)+3*simpletol(x,(1-sqrt(1-#1^2))/4)});
    }
    \newcommand{\plotsimplebounds}{%
        \plotsimplebound{0.25}{carrotorange}
        \plotsimplebound{0.5}{brilliantrose}
        \plotsimplebound{0.75}{tealgreen}
        \plotsimplebound{0.9}{amethyst}
        \plotsimplebound{0.98}{brown!75!black}
        \plotsimplebound{1}{black}
    }
    \begin{minipage}[b]{0.48\textwidth}
        \centering
        \begin{tikzpicture}
            \begin{axis}[
                width=0.98\textwidth,
                height=0.78\textwidth,
                xlabel={$\varepsilon$},
                ylabel={Contraction factor},
                ymin=-0.025, ymax=1.035,
                ytick={0,0.25,0.5,0.75,1},
                grid=major,
                major grid style={dashed, gray!25},
                tick label style={font=\small},
                title={(a) Logarithmic scale},
                title style={font=\small},
                xmode=log, xmin=1e-6, xmax=0.32,
                xtick={1e-6,1e-4,1e-2,1e-1},
                declare function={simpletol(\t,\emax)=1e-6*(\emax/1e-6)^\t;},
            ]
            \addplot[thick, carrotorange] table[x=epsilon,y=rho] {data/contraction_gamma_025.dat};
            \addplot[thick, brilliantrose] table[x=epsilon,y=rho] {data/contraction_gamma_050.dat};
            \addplot[thick, tealgreen] table[x=epsilon,y=rho] {data/contraction_gamma_075.dat};
            \addplot[thick, amethyst] table[x=epsilon,y=rho] {data/contraction_gamma_090.dat};
            \addplot[thick, brown!75!black] table[x=epsilon,y=rho] {data/contraction_gamma_098.dat};
            \addplot[thick, black] table[x=epsilon,y=rho] {data/contraction_gamma_100.dat};
            \plotsimplebounds
            \end{axis}
        \end{tikzpicture}
    \end{minipage}\hfill
    \begin{minipage}[b]{0.48\textwidth}
        \centering
        \begin{tikzpicture}
            \begin{axis}[
                width=0.98\textwidth,
                height=0.78\textwidth,
                xlabel={$\varepsilon$},
                ymin=-0.025, ymax=1.035,
                ytick={0,0.25,0.5,0.75,1},
                grid=major,
                major grid style={dashed, gray!25},
                tick label style={font=\small},
                title={(b) Linear scale},
                title style={font=\small},
                xmin=0, xmax=0.32,
                xtick={0,0.1,0.2,0.3},
                legend to name=tolerance-legend,
                legend columns=3,
                legend style={font=\small, draw=none,
                    /tikz/every even column/.append style={column sep=0.8em}},
                declare function={simpletol(\t,\emax)=\t*\emax;},
            ]
            \addplot[thick, carrotorange, forget plot] coordinates {(0,0.968245836552) (1e-6,0.968247804830)};
            \addplot[thick, carrotorange] table[x=epsilon,y=rho] {data/contraction_gamma_025.dat};
            \addlegendentry{$\gamma_B=0.25$}
            \addplot[thick, brilliantrose, forget plot] coordinates {(0,0.866025403784) (1e-6,0.866027269818)};
            \addplot[thick, brilliantrose] table[x=epsilon,y=rho] {data/contraction_gamma_050.dat};
            \addlegendentry{$\gamma_B=0.5$}
            \addplot[thick, tealgreen, forget plot] coordinates {(0,0.661437827766) (1e-6,0.661439489207)};
            \addplot[thick, tealgreen] table[x=epsilon,y=rho] {data/contraction_gamma_075.dat};
            \addlegendentry{$\gamma_B=0.75$}
            \addplot[thick, amethyst, forget plot] coordinates {(0,0.435889894354) (1e-6,0.435891330246)};
            \addplot[thick, amethyst] table[x=epsilon,y=rho] {data/contraction_gamma_090.dat};
            \addlegendentry{$\gamma_B=0.9$}
            \addplot[thick, brown!75!black, forget plot] coordinates {(0,0.198997487421) (1e-6,0.198998686420)};
            \addplot[thick, brown!75!black] table[x=epsilon,y=rho] {data/contraction_gamma_098.dat};
            \addlegendentry{$\gamma_B=0.98$}
            \addplot[thick, black, forget plot] coordinates {(0,0.000000000000) (1e-6,0.000001000001)};
            \addplot[thick, black] table[x=epsilon,y=rho] {data/contraction_gamma_100.dat};
            \addlegendentry{$\gamma_B=1$}
            \plotsimplebounds
            \end{axis}
        \end{tikzpicture}
    \end{minipage}
    \par\smallskip
    \begingroup
    \pgfplotslegendfromname{tolerance-legend}
    \endgroup
    \caption{The guaranteed geometric contraction factor $\rho^\star$ as a function of the preconditioning error~$\varepsilon$, on logarithmic (left) and linear (right) scales. Each solid curve ends at $(\varepsilon_{\max},\rho_{\max})$. The dashed curves show the bound $\rho_B+3\varepsilon$ from Corollary~\ref{cor:simple-explicit} for $\varepsilon\leq(1-\rho_B)/4$. As $\varepsilon\to0$, the curves approach the Elman factor $\rho_B$.}
    \label{fig:tolerance_rates}
\end{figure}

Figure~\ref{fig:max_admin} visualizes the maximal admissible preconditioning error as a function of $\gamma_B$. Figure~\ref{fig:tolerance_rates} shows how the guaranteed contraction factor depends on the preconditioning error in the admissible region. When $\gamma_B \geq 0.25$ and $\varepsilon \lesssim 10^{-2}$, the guaranteed geometric factor $\rho^*$ follows the exact Elman factor $\rho_B$ closely. The region $\varepsilon \gtrsim 10^{-2}$ shows the phase shift in the factor~$\rho^*$: in this interval, the guaranteed bound slips away from the Elman bound, and it eventually ceases to exist.

\section{Numerical illustration}
\label{sec:experiments}
\label{sec:experiment_convection_diffusion}
We illustrate Theorem~\ref{thm:main} using a convection--diffusion problem on the unit square with periodic boundary conditions:
\begin{equation}
\label{eq:experiment_pde}
  u-\nu\Delta u+c\cdot\nabla u=f,
  \quad
  \nu=0.01,\quad c=s(0.15,0.10)^T,
\end{equation}
where $s\in\{1,10^{-3}\}$ and $f(x,y)=\exp(12\cos(2\pi x)+6\cos(2\pi y))$. %

For a numerical solution, we use second-order centred differences on a uniform $32\times32$ grid, which gives a system of dimension $N=1024$. We normalize the right-hand side so that $\|b\|=1$. We decompose the system matrix $A$ as $A=M+C$, where $M:=I-\nu L$  is a symmetric positive definite matrix such that $L$ is the centred-difference discretization of the Laplacian operator, and $C$ is the centred-difference discretization of the convection operator $c\cdot\nabla u$. We use symmetric-part preconditioning, that is, we use $M$ as the reference preconditioner and approximately solve $Mz_j=v_j$ by unpreconditioned CG starting from the zero vector, and using $\varepsilon$ as the inner tolerance, that is, stopping the iteration when $\|v_j-Mz_j\|\le\varepsilon$.

For a periodic centred-difference discretization with constant real coefficients, $C$ is skew-symmetric, and $M$ and $C$ are block circulant with circulant blocks and therefore commute. It follows that $C$ and $M^{-1}$ commute, and therefore $CM^{-1}$ is skew-symmetric. Hence, the symmetric part of $B$ is the identity, given that
\[
  B=AM^{-1}=I+CM^{-1}.
\]
It then follows that the entire numerical range $\Wnum(B)$ has a real part equal to 1, and for any real unit vector $v$ it holds that $v^TBv=1$. Hence, $1\in\Wnum(B)$ and $\delta_B=1$. %

With $\delta_B=1$, we obtain $\gamma_B=1/\|B\|\approx0.753189$ for $s=1$ and $\gamma_B\approx0.999999619$ for $s=10^{-3}$. Both inner tolerances $\varepsilon\in\{0.01,0.03\}$ satisfy $\varepsilon<\varepsilon_{\max}$ for both convection strengths $s$. We compute $\rho^\star$ as the smaller root of $U(\rho)=\varepsilon$.

\begin{figure}[htbp]
    \centering
    \begin{minipage}[b]{0.48\textwidth}
        \centering
        \begin{tikzpicture}
            \begin{axis}[
                width=0.96\textwidth,
                height=0.90\textwidth,
                xlabel={Outer iteration $m$},
                ylabel={$\|r_m^{\FG}\|/\|r_0\|$},
                ymode=log, ymin=1e-14, ymax=2,
                ytick={1,1e-4,1e-8,1e-12},
                xmin=0, xmax=23, xtick={0,5,10,15,20},
                grid=major,
                major grid style={dashed, gray!25},
                tick label style={font=\small},
                title={(a) $s=1$},
                title style={font=\small},
            ]
            \addplot[thick, black, forget plot]
                table[x=iteration,y=relative_residual] {data/convection_diffusion_reference_residual.dat};
            \addplot[thick, carrotorange, mark=o, mark size=1.8pt,
                mark repeat=4, mark phase=2, forget plot]
                table[x=iteration,y=relative_residual] {data/convection_diffusion_eps_1e2_residual.dat};
            \addplot[thick, tealgreen, mark=square, mark size=1.8pt,
                mark repeat=4, mark phase=3, forget plot]
                table[x=iteration,y=relative_residual] {data/convection_diffusion_eps_3e2_residual.dat};
            \addplot[thick, black, dashed, forget plot]
                table[x=iteration,y=geometric_bound] {data/convection_diffusion_reference_residual.dat};
            \addplot[thick, carrotorange, dashed, forget plot]
                table[x=iteration,y=geometric_bound] {data/convection_diffusion_eps_1e2_residual.dat};
            \addplot[thick, tealgreen, dashed, forget plot]
                table[x=iteration,y=geometric_bound] {data/convection_diffusion_eps_3e2_residual.dat};
            \end{axis}
        \end{tikzpicture}
    \end{minipage}\hfill
    \begin{minipage}[b]{0.48\textwidth}
        \centering
        \begin{tikzpicture}
            \begin{axis}[
                width=0.96\textwidth,
                height=0.90\textwidth,
                xlabel={Outer iteration $m$},
                ymode=log, ymin=1e-14, ymax=2,
                ytick={1,1e-4,1e-8,1e-12},
                xmin=0, xmax=7, xtick={0,1,2,3,4,5,6,7},
                grid=major,
                major grid style={dashed, gray!25},
                tick label style={font=\small},
                title={(b) $s=10^{-3}$},
                title style={font=\small},
                legend to name=convection-diffusion-legend,
                legend columns=2,
                legend style={font=\small, draw=none,
                    /tikz/every even column/.append style={column sep=0.8em}},
            ]
            \addplot[thick, black]
                table[x=iteration,y=relative_residual] {data/convection_diffusion_weak_reference_residual.dat};
            \addlegendentry{Exact reference}
            \addlegendimage{thick, black, dashed}
            \addlegendentry{Geometric bounds}
            \addplot[thick, carrotorange, mark=o, mark size=1.8pt]
                table[x=iteration,y=relative_residual] {data/convection_diffusion_weak_eps_1e2_residual.dat};
            \addlegendentry{$\varepsilon=0.01$}
            \addplot[thick, tealgreen, mark=square, mark size=1.8pt]
                table[x=iteration,y=relative_residual] {data/convection_diffusion_weak_eps_3e2_residual.dat};
            \addlegendentry{$\varepsilon=0.03$}
            \addplot[thick, black, dashed, forget plot]
                table[x=iteration,y=geometric_bound] {data/convection_diffusion_weak_reference_residual.dat};
            \addplot[thick, carrotorange, dashed, forget plot]
                table[x=iteration,y=geometric_bound] {data/convection_diffusion_weak_eps_1e2_residual.dat};
            \addplot[thick, tealgreen, dashed, forget plot]
                table[x=iteration,y=geometric_bound] {data/convection_diffusion_weak_eps_3e2_residual.dat};
            \end{axis}
        \end{tikzpicture}
    \end{minipage}
    \par\smallskip
    \begingroup
    \pgfplotslegendfromname{convection-diffusion-legend}
    \endgroup
    \caption{FGMRES for \eqref{eq:experiment_pde} with (a) $s=1$ and (b) $s=10^{-3}$. Solid curves and markers denote the residuals. Dashed curves show the corresponding geometric bounds, using $\rho_B$ for exact preconditioning and $\rho^\star$ for inexact preconditioning.}
    \label{fig:convection_diffusion}
\end{figure}
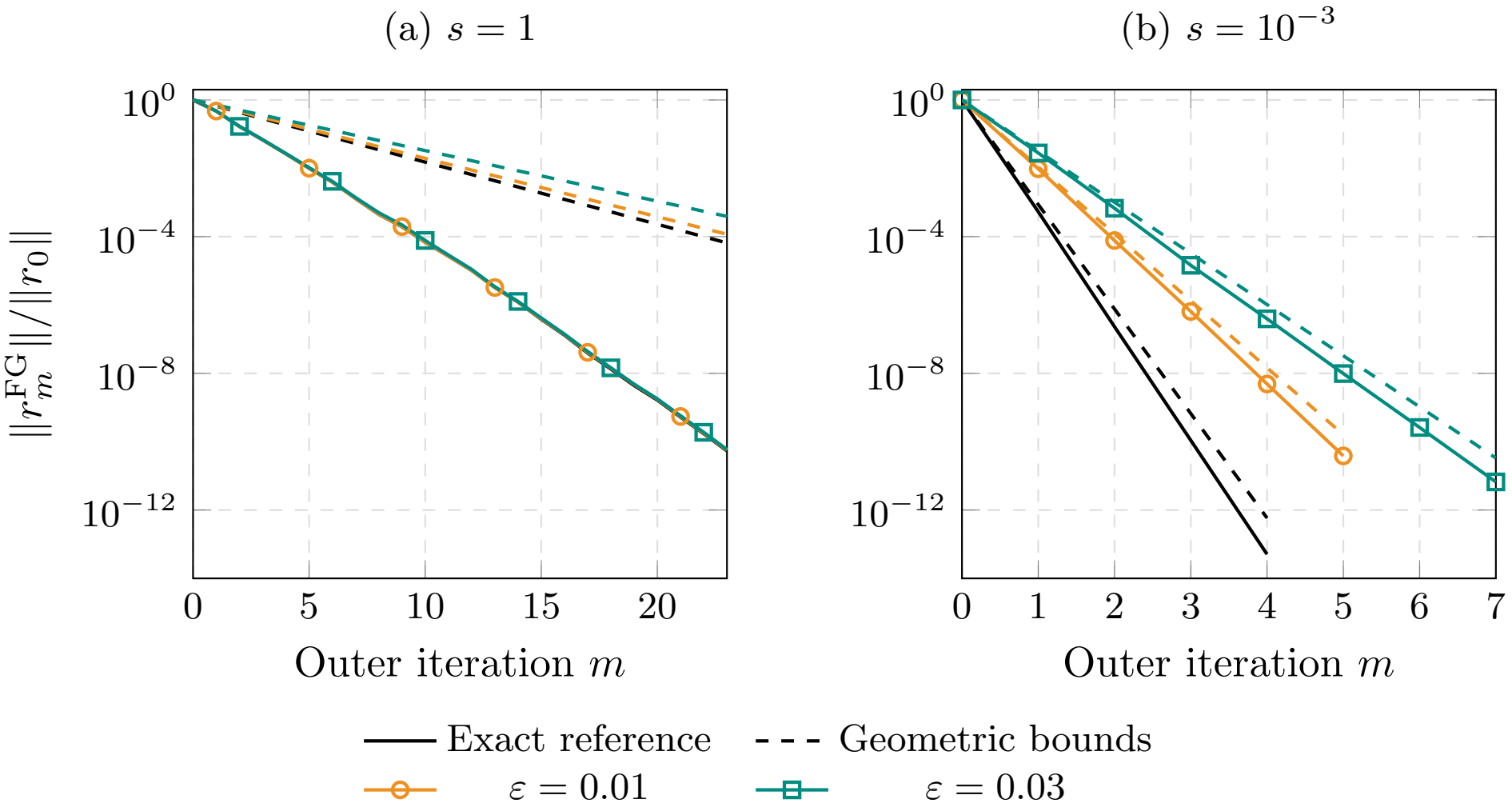

We run FGMRES with initial guess $x_0=0$ and stop when $\|b-Ax_m^\mathrm{FG}\|\le10^{-10}$. Figure~\ref{fig:convection_diffusion} compares the resulting residuals with the geometric bounds.

For $s=1$, all three preconditioning strategies give almost identical convergence behaviour. %
Although the bounds are rather loose in this case, they guarantee geometric convergence with contraction factors $\rho^\star\approx0.674725$ and $0.711032$ for $\varepsilon=0.01$ and $0.03$, 
respectively. 
For both of these inexact preconditioning approaches, the bound \eqref{eq:oldbnd} from~\cite{GN26} does not guarantee convergence: all of the values $\mu_j=\|v_j-Az_j\|$ %
exceed $0.5$, and hence the convergence condition $\mu_j\leq0.5$ for all $j$ required by the bound is not satisfied. %
This example demonstrates that the bound of this paper can guarantee geometric convergence in cases where the sharp worst-case bound \eqref{eq:oldbnd} stagnates. This is made possible by the additional assumption of this paper that the preconditioners remain sufficiently close to a common reference preconditioner.

For $s=10^{-3}$, the effect of the inner tolerance on the convergence rate is more pronounced. The exact method requires $4$ outer iterations, while $\varepsilon=0.01$ and $0.03$ require $5$ and $7$, respectively. In this case, the geometric bounds follow the residuals more closely.

\section{Discussion} 
\label{sec:discuss}

Let us discuss  implications of our analysis. 

\subsection{The case $M=A$}
When $M = A$, i.e., the reference preconditioner is $A$ itself,  $\mu$ in \eqref{eq:mu} and $\varepsilon$ in  \eqref{eq:bndintro} impose the same residual requirement on the preconditioner. And the function $U(\rho)$ in Theorem~\ref{thm:main} reduces to 
\[
U(\rho) = \rho \sqrt{\frac{1-\rho}{1+\rho}}.
\]
We find that \[
\varepsilon_{\max}:=\max_{\rho\in (0,1)} U(\rho) = \sqrt{\frac{5\sqrt{5}-11}{2}}
=0.3003\ldots,
\]
hence the theorem only guarantees geometric FGMRES convergence as long as $\varepsilon\leq \varepsilon_{\max}$. This is in contrast to the result in \cite{GN26}, where geometric convergence was proven for $\varepsilon=\mu\leq 1/2$. 
Furthermore, upon inspecting the function 
$U^{-1}(\varepsilon)$, which is the best possible (smallest~$\rho$) convergence factor as per Theorem~\ref{thm:main}, we find that
\[
U^{-1}(\varepsilon) \geq \sin(0.5 \arcsin(2\varepsilon)) =: \nu(\varepsilon),
\]
where $\nu$ is the phase-two convergence factor from~\cite{GN26}. 

In view of this, it may appear that Theorem~\ref{thm:main} is of little use: it has a narrower $\varepsilon$-range of applicability, and if it applies, the predicted convergence factor~$\rho$ is worse. 
This is somewhat counter-intuitive given that Theorem~\ref{thm:main} uses spectral information about~$A$ and $M$, while the bound from~\cite{GN26} was completely matrix-independent. 

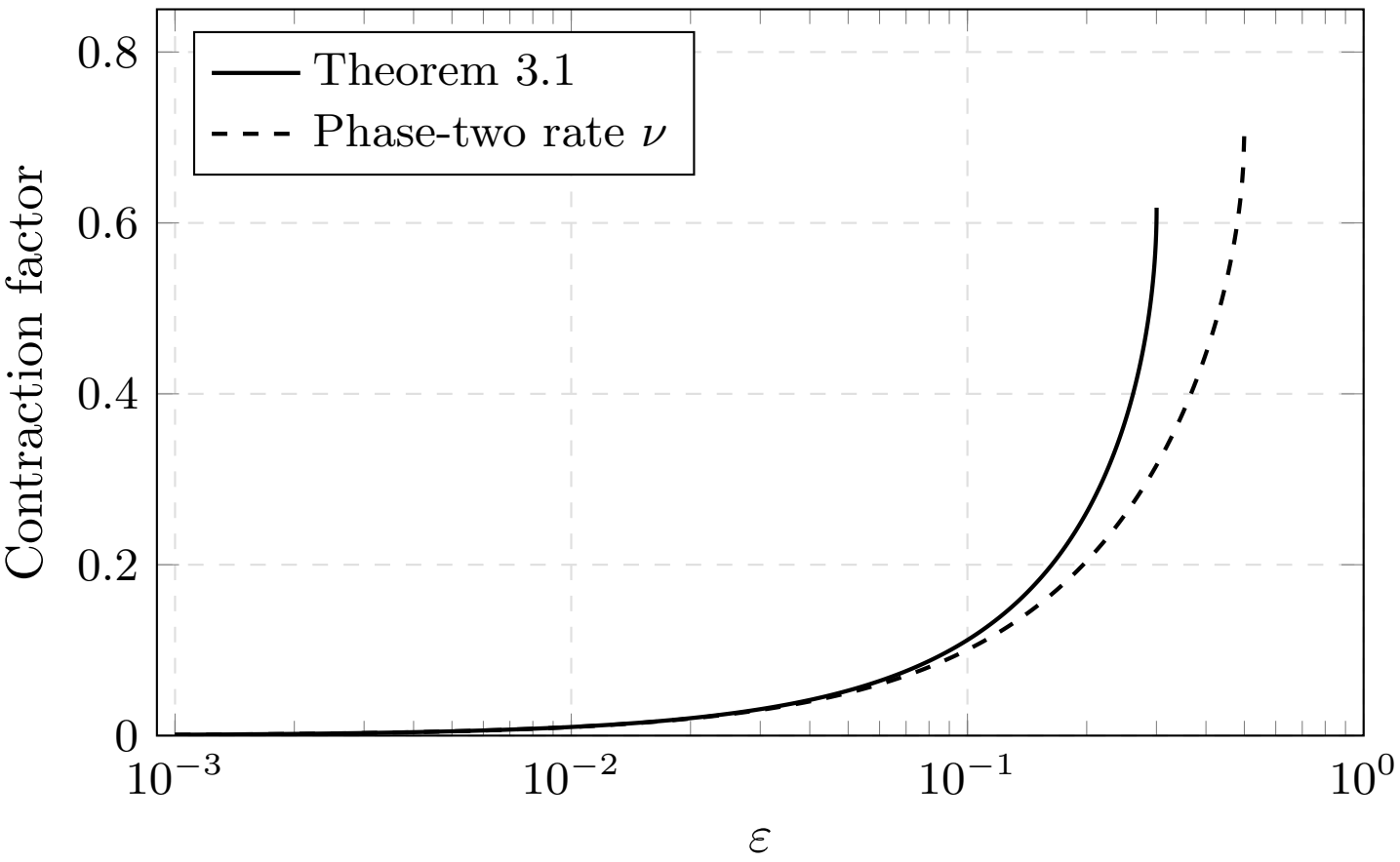
\begin{figure}[ht]
    \centering
    
    \begin{tikzpicture}
        \begin{semilogxaxis}[
            width=0.75\textwidth,
            height=0.5\textwidth,
            xlabel={$\varepsilon$},
            ylabel={Contraction factor},
            xmin=0.0009, xmax=1,
            ymin=0, ymax=0.85,
            xtick={0.001,0.01,0.1,1},
            ytick={0,0.2,0.4,0.6,0.8},
            grid=major,
            major grid style={dashed, gray!25},
            tick label style={font=\small},
            legend pos=north west,
            legend columns=1,
            legend style={font=\small, draw=black, fill=white},
            legend cell align=left,
            no markers
        ]
        \addplot[thick, black,
            domain=-3:{ln(0.618)/ln(10)}, samples=1000, variable=\t]
            ({10^\t*sqrt((1-10^\t)/(1+10^\t))},{10^\t});
        \addlegendentry{Theorem~\ref*{thm:main}}
        \addplot[thick, black, dashed,
            domain=-3:{ln(0.5)/ln(10)}, samples=1000, variable=\t]
            ({10^\t},{sin(0.5*asin(min(1,2*10^\t)))});
        \addlegendentry{Phase-two rate $\nu$}
        \end{semilogxaxis}
    \end{tikzpicture}
    \caption{Comparing predicted convergence factors when $M=A$.}
    \label{fig:bndcompare}
\end{figure}

This apparent contradiction can be resolved as follows. First, when $A=M$, Theorem~\ref{thm:main} actually becomes spectrally independent since $B=AM^{-1}=I$. The $A$-dependent terms reduce to constants: $\gamma_B=1$, $\rho_B=0$.  Second, for sufficiently small~$\varepsilon$, the difference between $U^{-1}(\varepsilon)$ and $\nu(\varepsilon)$ is tiny; see, Figure~\ref{fig:bndcompare}. Both functions decrease like $\varepsilon$ as $\varepsilon\to 0$. And when $\varepsilon\leq 0.1$, we already have
\[
1.12\cdot \nu(\varepsilon) \geq U^{-1}(\varepsilon) \geq  \nu(\varepsilon).
\]
Indeed, it is only in the region of approximately $\varepsilon \in [0.1, \varepsilon_{\max}]$ where Theorem~\ref{thm:main} predicts a  significantly more pessimistic rate than $\nu(\varepsilon)$. \emph{However, in this regime, the preconditioners $M_j$ are applied so inaccurately that $M=A$ may no longer be a reasonable choice for the reference preconditioner.} 
While $M=A$ is optimal in the sense that $B=AM^{-1}=I$ and the Elman contraction factor $\rho_B = 0$, another choice of $M$ may significantly reduce $\varepsilon$ and therefore improve the predicted rate of Theorem~\ref{thm:main}. The choice of the reference preconditioner $M$ is not unique, and the strength of Theorem~\ref{thm:main} lies in the fact that we have a choice. 

\subsection{Variable inner tolerances} 

The geometric convergence result established in Theorem~\ref{thm:main}  is specific to FGMRES and should be understood in the context of its \emph{self-correcting nature} as follows. 
Since FGMRES minimizes the true residual norm $\|r_m^\mathrm{FG}\|$  over the space spanned by the preconditioned vectors $z_j$, inaccuracies introduced by the variable preconditioners do not necessarily limit the attainable accuracy of the method. 
In particular, FGMRES can converge to an arbitrarily small residual norm even when the applications $z_j = M_j^{-1}v_j$ of the reference preconditioner~$M$ are rather inexact. 
Our analysis shows that this convergence is geometric whenever the  inner residual norms $\varepsilon_j$ are uniformly bounded by a sufficiently small constant~$\varepsilon$, independently of the outer iteration count.

Relaxation strategies for Krylov subspace methods with inexact matrix--vector products were proposed by Bouras and 
Frayss\'e~\cite{bouras2005inexact} and subsequently analyzed by Simoncini and Szyld~\cite{simoncini2003theory} and van den Eshof and Sleijpen~\cite{vdE2004}.
Here the situation is somewhat different to FGMRES: in inexact methods, errors in the matrix--vector products used to generate the Krylov basis give 
rise to a discrepancy between the computed and the true residuals. 
The errors committed in earlier iterations remain present in the 
inexact Arnoldi relation and may limit the attainable accuracy of 
the methods. However, as discussed in~\cite{simoncini2003theory}, 
the contributions of these errors to the residual gap are weighted 
by the corresponding coefficients in the linear combination of 
the Krylov basis vectors. Since these coefficients typically decrease 
in magnitude as the iteration progresses, the matrix--vector products 
can be performed with increasing inexactness without necessarily 
compromising the desired final accuracy. By carefully balancing the 
inaccuracies across the iterations, one can thus often achieve a 
prescribed residual tolerance at a reduced computational cost.

Relaxation strategies can be employed in FGMRES, e.g., when the preconditioning operation involves the approximate solution of an 
inner linear system. 
However, in both inexact Krylov  methods 
and FGMRES, increasing the level of inexactness may eventually lead 
to a deterioration of the convergence. While our geometric 
convergence bound in Theorem~\ref{thm:main} requires a uniform bound on the inner residual norms, the perturbation recurrence in Lemma~\ref{lem:eta_recurrence} holds for variable inner tolerances~$\varepsilon_j$. In combination with Theorem~\ref{thm:Elman-like}, it provides a means of illustrating the effect of relaxing the inner tolerance on the convergence of FGMRES.

To demonstrate this, we revisit the convection--diffusion problem 
\eqref{eq:experiment_pde} and compare a constant inner stopping tolerance with a relaxation strategy of the form
\[
    \tau_j = \tau_1
    \left(\frac{\|r_0\|}{\|r_{j-1}^{\mathrm{FG}}\|}\right)^\alpha,
\]
where $\alpha > 0$ controls the rate of relaxation and the inner 
CG iteration is terminated when $\varepsilon_j \leq \tau_j$. 
We compute a posteriori residual bounds by 
combining Theorem~\ref{thm:Elman-like} with the upper bound on $\eta_m$ obtained from the recurrence in Lemma~\ref{lem:eta_recurrence}.

\begin{figure}[!htbp]
    \centering
    \begin{minipage}[t]{0.48\textwidth}
        \centering
        \begin{tikzpicture}
            \begin{axis}[
                width=0.92\textwidth, height=0.95\textwidth,
                xlabel={Outer iteration $m$},
                ylabel={$\|r_m^{\FG}\|/\|r_0\|$},
                ymode=log, ymin=1e-12, ymax=2,
                ytick={1,1e-2,1e-4,1e-6,1e-8,1e-10,1e-12},
                xmin=0, xmax=9, xtick={0,1,2,3,4,5,6,7,8,9},
                grid=major, major grid style={dashed, gray!25},
                tick label style={font=\small},
                title={(a) Residuals and bounds}, title style={font=\small},
                legend to name=weak-strategies-residual-legend,
                legend columns=2,
                legend style={font=\scriptsize, draw=none},
            ]
            \addplot[thick, carrotorange, forget plot]
                table[x=iteration,y=relative_residual] {data/weak_tolerances_eps001_alpha015_fixed_residual.dat};
            \addplot[thick, carrotorange, dashed, forget plot]
                table[x=iteration,y=recurrence_bound] {data/weak_tolerances_eps001_alpha015_fixed_residual.dat};
            \addplot[thick, tealgreen, forget plot]
                table[x=iteration,y=relative_residual] {data/weak_tolerances_eps001_alpha015_increasing_residual.dat};
            \addplot[thick, tealgreen, dashed, forget plot]
                table[x=iteration,y=recurrence_bound] {data/weak_tolerances_eps001_alpha015_increasing_residual.dat};
            \addlegendimage{thick, black}
            \addlegendentry{Residual\ \ \ }
            \addlegendimage{thick, black, dashed}
            \addlegendentry{Bound}
            \end{axis}
        \end{tikzpicture}
    \end{minipage}\hfill
    \begin{minipage}[t]{0.48\textwidth}
        \centering
        \begin{tikzpicture}
            \begin{axis}[
                width=0.92\textwidth, height=0.95\textwidth,
                xlabel={Outer iteration $m$},
                ylabel={Inner stopping tolerance},
                ymin=0.005, ymax=0.28,
                ytick={0.01,0.05,0.1,0.15,0.2,0.25},
                yticklabels={$0.01$,$0.05$,$0.1$,$0.15$,$0.2$,$0.25$},
                xmin=0, xmax=9, xtick={0,1,2,3,4,5,6,7,8,9},
                grid=major, major grid style={dashed, gray!25},
                tick label style={font=\small},
                title={(b) Inner tolerances}, title style={font=\small},
                legend to name=weak-strategies-tolerance-legend,
                legend columns=3,
                legend style={font=\scriptsize, draw=none},
            ]
            \addplot[thick, carrotorange, forget plot]
                table[x=iteration,y=tolerance] {data/weak_tolerances_eps001_alpha015_fixed_diagnostics.dat};
            \addplot[thick, tealgreen, forget plot]
                table[x=iteration,y=tolerance] {data/weak_tolerances_eps001_alpha015_increasing_diagnostics.dat};
            \addlegendimage{only marks, mark=square*, carrotorange}
            \addlegendentry{Constant tolerance\ \ \ }
            \addlegendimage{only marks, mark=square*, tealgreen}
           \addlegendentry{Relaxing tolerance}
            \addlegendimage{only marks, mark=square*, violet}
            \end{axis}
        \end{tikzpicture}
    \end{minipage}
    \par\medskip
    \begingroup
    \pgfplotslegendfromname{weak-strategies-tolerance-legend}
    \endgroup
    \par\smallskip
    \begingroup
    \pgfplotslegendfromname{weak-strategies-residual-legend}
    \endgroup
    \caption{FGMRES for \eqref{eq:experiment_pde} with $s=10^{-3}$ and two inner tolerance strategies (constant versus relaxing).  In~(a), solid curves show the relative residuals and dashed curves show the a posteriori bounds of Theorem~\ref{thm:Elman-like}, using the upper bound on $\eta_m$ from Lemma~\ref{lem:eta_recurrence}. The prescribed inner tolerances are shown in~(b).}
    \label{fig:convection_diffusion_weak_tolerance_strategies}
\end{figure}
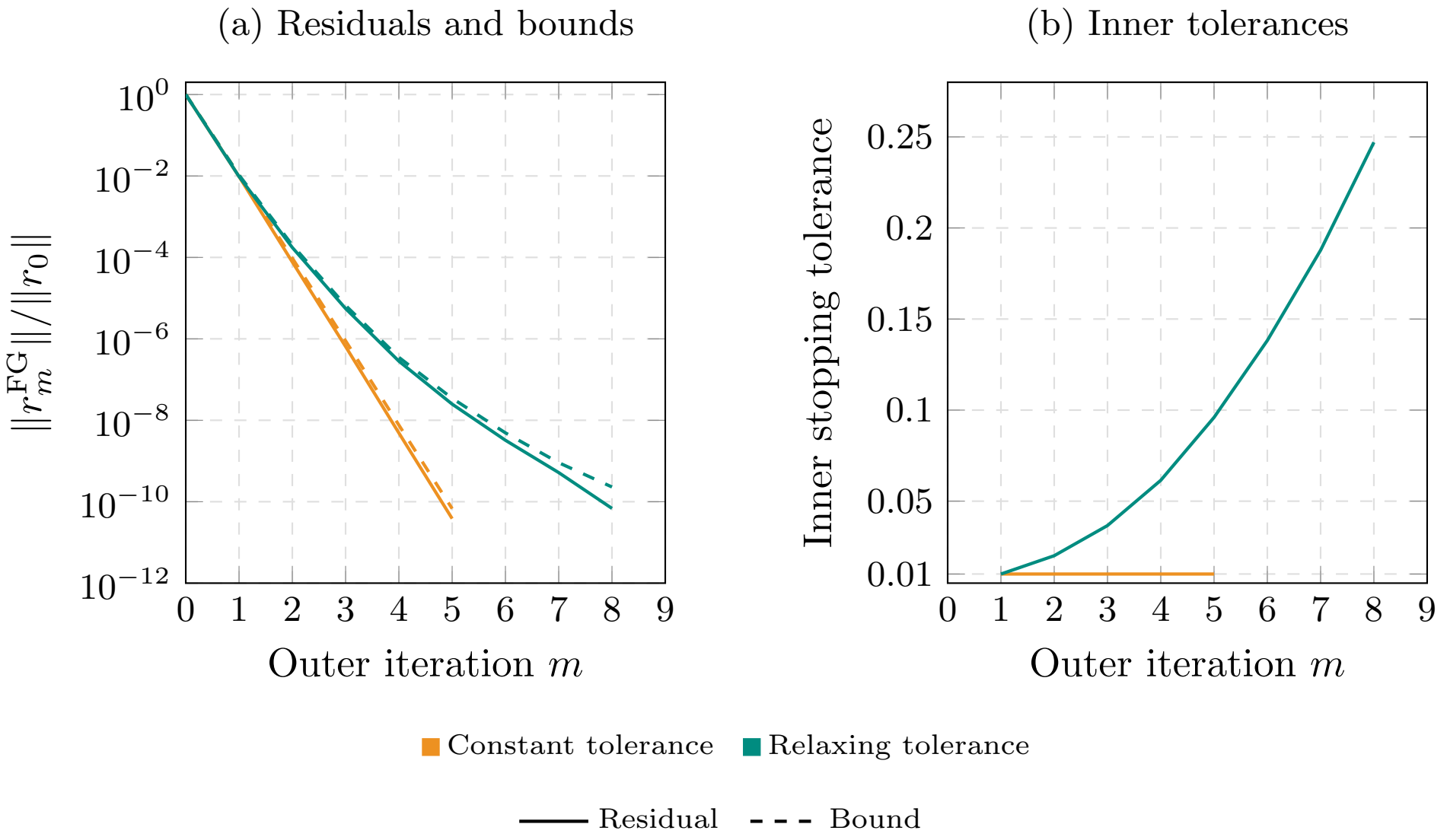

Figure~\ref{fig:convection_diffusion_weak_tolerance_strategies} shows the results for $s = 10^{-3}$, using 
$\tau_1 = 0.01$ and $\alpha = 0.15$ for the relaxation strategy. 
While the constant inner tolerance results in an approximately 
constant contraction factor, both the actual convergence and the 
corresponding bound deteriorate as the inner tolerance is relaxed. 
Table~\ref{tab:convection_diffusion_weak_cg_iterations} shows the number of inner CG iterations required at each 
outer FGMRES iteration. Although relaxing the inner tolerance reduces the 
number of CG iterations per outer iteration, the additional outer 
iterations in this example offset these savings. The constant and 
relaxing strategies require a total of 110 and 115 inner CG 
iterations, respectively.

\begin{table}[!htbp]
    \centering
    \caption{Number  of inner CG iterations at each outer  iteration for the two strategies of Figure~\ref{fig:convection_diffusion_weak_tolerance_strategies}.}
    \label{tab:convection_diffusion_weak_cg_iterations}
    \begin{tabular}{lrrrrrrrrr}
        \toprule
        & \multicolumn{8}{c}{Outer iteration $m$} & \\
        \cmidrule(lr){2-9}
        Strategy & 1 & 2 & 3 & 4 & 5 & 6 & 7 & 8 & Total \\
        \midrule
        Constant & 20 & 24 & 22 & 24 & 20 & -- & -- & -- & \textbf{110} \\
        Relaxing & 20 & 20 & 17 & 15 & 12 & 11 & 10 & 10 & \textbf{115} \\
        \bottomrule
    \end{tabular}
\end{table}

This example illustrates the trade-off between the accuracy of 
the preconditioning operations and the convergence rate of FGMRES. 
While relaxing the inner tolerance may be beneficial when the aim 
is to reach a prescribed outer residual tolerance at minimal 
computational cost, maintaining a sufficiently small uniform bound 
on the inner residual norms provides a guarantee of geometric 
convergence throughout the iteration.

\section{Conclusion}\label{sec:conclude}

The a priori convergence bounds derived in this paper establish a direct connection between the accuracy of inexact preconditioning, the field-of-values properties of the preconditioned operator, and the convergence rate of FGMRES. In particular, we have shown that sufficiently accurate applications of the reference preconditioner guarantee geometric convergence of FGMRES. Our results also shed light on the relaxation strategies developed for inexact Krylov methods in~\cite{bouras2005inexact,simoncini2003theory,vdE2004} by providing a theoretical 
means of assessing the effect of increasing inexactness on the 
convergence rate of FGMRES.

As would be expected from any a priori bound based on the field of values, our bound can be rather pessimistic. One possible future research direction is the  derivation of a multistep bound for FGMRES, in the same spirit as Beckermann's refinement of Elman's bound for GMRES. Figure~\ref{fig:convection_diffusion}~(a) shows one case where further improvements to the bound would be beneficial.

\section*{Reproducibility}
The code for reproducing the figures and numerical experiments in this paper can be found on
\medskip
\begin{center}
\url{https://github.com/NymanLauri/Elman-type-bound-for-FGMRES}
\end{center}

\section*{Acknowledgments} Both authors acknowledge funding from the UK’s Engineering and Physical Sciences Research Council (EPSRC grant EP/Z533786/1). SG is
supported by Royal Society Industry Fellowship IF/R1/231032.

\bibliographystyle{plain}
\bibliography{refs}

@PREAMBLE{ "\newcommand{\noopsort}[1]{} "
# "\newcommand{\printfirst}[2]{#1} "
# "\newcommand{\singleletter}[1]{#1} "
# "\newcommand{\switchargs}[2]{#2#1} " }

@string{laa = {Linear Algebra Appl.}}

@string{sinum = {SIAM J.\ Numer.\ Anal.}}

@string{sissc = {SIAM J.\ Sci.\ Stat.\ Comput.}}

@string{acta = {Acta Numer.}}

@phdthesis{Elman1982,
  author  = {H. C. Elman},
  title   = {Iterative Methods for Large Sparse Nonsymmetric Systems of Linear Equations},
  school  = {Department of Mathematics, Yale University},
  address = {New Haven, CT},
  year    = {1982}
}

@article{EiermannErnst2001,
  author  = {Eiermann, M. and Ernst, O. G.},
  title   = {Geometric Aspects of the Theory of {K}rylov Subspace Methods},
  journal = acta,
  volume  = {10},
  year    = {2001},
  pages   = {251--312}
}

@article{liesen2012field,
  title={The field of values bound on ideal {GMRES}},
  author={Liesen, J. and Tich{\`y}, P.},
  journal={arXiv:1211.5969},
  year={2012}
}

@article{simoncini2003theory,
  title     = {Theory of inexact {K}rylov subspace methods and applications to scientific computing},
  author    = {Simoncini, V. and Szyld, D. B.},
  journal   = {SIAM J. Sci. Comput.},
  volume    = {25},
  number    = {2},
  pages     = {454--477},
  year      = {2003},
  publisher = {SIAM}
}

@article{embree2025,
title = {Extending {E}lman's bound for {GMRES}},
journal = laa,
volume = {726},
pages = {54-70},
year = {2025},
issn = {0024-3795},
author = {M. Embree}
}

@article{SaadSchultz1986,
  author  = {Y. Saad and M. Schultz},
  title   = {{GMRES:} {A} Generalized Minimal Residual Algorithm for Solving Nonsymmetric Linear Systems},
  journal = sissc,
  volume  = {7},
  number  = {3},
  pages   = {856--869},
  year    = {1986}
}

@article{notay2000flexible,
author = {Notay, Y.},
title = {Flexible Conjugate Gradients},
journal = {SIAM J. Sci. Comput.},
volume = {22},
number = {4},
pages = {1444-1460},
year = {2000}
}

@article{EisenstatElmanSchultz1983,
  title   = {Variational Iterative Methods for Nonsymmetric Systems of Linear Equations},
  author  = {S. C. Eisenstat and H. C. Elman and M. H. Schultz},
  journal = sinum,
  volume  = {20},
  number  = {2},
  pages   = {345--357},
  year    = {1983}
}

@article{vdE2004,
author = {{van den Eshof}, J. and Sleijpen, G. L. G.},
title = {Inexact {K}rylov Subspace Methods for Linear Systems},
journal = {SIAM J. Matrix Anal. Appl.},
volume = {26},
number = {1},
pages = {125-153},
year = {2004},
doi = {10.1137/S0895479802403459}
}

@article{beckermann2005some,
  title     = {Some remarks on the {E}lman estimate for {GMRES}},
  author    = {B. Beckermann and {S.\, A. Goreinov} and {E.\, E. Tyrtyshnikov}},
  journal   = {SIAM J. Matrix Anal. Appl.},
  volume    = {27},
  number    = {3},
  pages     = {772--778},
  year      = {2005},
  publisher = {SIAM}
}

@article{starke1997field,
  title={Field-of-values analysis of preconditioned iterative methods for nonsymmetric elliptic problems},
  author={Starke, G.},
  journal={Numer. Math.},
  volume={78},
  number={1},
  pages={103--117},
  year={1997},
  publisher={Springer}
}

@article{saad1993flexible,
  title     = {A flexible inner-outer preconditioned {GMRES} algorithm},
  author    = {Saad, Y.},
  journal   = {SIAM J. Sci. Comput.},
  volume    = {14},
  number    = {2},
  pages     = {461--469},
  year      = {1993},
  publisher = {SIAM}
}

@article{bouras2005inexact,
author = {Bouras, A. and Frayss{\'e}, V.},
title = {Inexact Matrix-Vector Products in {K}rylov Methods for Solving Linear Systems: {A} Relaxation Strategy},
journal = {SIAM J. Matrix Anal.  Appl.},
volume = {26},
number = {3},
pages = {660--678},
year = {2005}
}

@article{knyazev2007steepest,
author = {Knyazev, A. V. and Lashuk, I.},
title = {Steepest Descent and Conjugate Gradient Methods with Variable Preconditioning},
journal = {SIAM J. Matrix Anal. Appl.},
volume = {29},
number = {4},
pages = {1267-1280},
year = {2008}
}

@article{simoncini2002flexible,
  title     = {Flexible inner-outer {K}rylov subspace methods},
  author    = {Simoncini, V. and Szyld, D. B.},
  journal   = {SIAM J. Numer. Anal.},
  volume    = {40},
  number    = {6},
  pages     = {2219--2239},
  year      = {2002},
  publisher = {SIAM}
}

@article{knoll2004jacobian,
  title     = {Jacobian-free {N}ewton--{K}rylov methods: a survey of approaches and applications},
  author    = {{D.\, A. Knoll} and {D.\, E. Keyes}},
  journal   = {J. Comput. Phys.},
  volume    = {193},
  number    = {2},
  pages     = {357--397},
  year      = {2004},
  publisher = {Elsevier}
}

@article{GN26,
  title   = {Flexible {GMRES} converges in two phases},
  author  = {G\"{u}ttel, S. and Nyman, L.},
  year    = {2026},
  journal  = {arXiv:2604.27971, accepted for publication in SIAM J.~Sci.~Comput.}
}

\end{document}